\pdfoutput=1
\documentclass[11pt]{amsart}
\usepackage{amssymb,mathtools}
\usepackage[hmargin=20mm,vmargin=30mm]{geometry}
\usepackage[T1]{fontenc}
\usepackage{lmodern}
\usepackage{microtype}
\usepackage[hidelinks]{hyperref}
\numberwithin{equation}{section}
\theoremstyle{plain}
\newtheorem{thm}{Theorem}[section]
\newtheorem{prop}[thm]{Proposition}
\newtheorem{lem}[thm]{Lemma}
\newtheorem*{introthm}{Theorem}

\newcommand{\C}{\mathbb{C}}
\newcommand{\F}{\mathbb{F}}
\newcommand{\Z}{\mathbb{Z}}
\newcommand{\Q}{\mathbb{Q}}

\newcommand{\ch}{\operatorname{ch}}
\newcommand{\Dist}{\operatorname{Dist}}
\newcommand{\End}{\operatorname{End}}
\newcommand{\Hom}{\operatorname{Hom}}
\newcommand{\ind}{\operatorname{ind}}
\newcommand{\rad}{\operatorname{rad}}
\newcommand{\Sym}{\operatorname{Sym}}

\newcommand{\GL}{\mathrm{GL}}

\newcommand{\cD}{\mathcal{D}}
\newcommand{\cP}{\mathcal{P}}

\newcommand{\qbinom}[2]{\genfrac{[}{]}{0pt}{}{#1}{#2}_{q}}

\title{Representations of $\GL_n$ over $\Z/p^m\Z$ and supercongruences for hypergeometric polynomials}
\author{Atsushi Ichino}
\address{Department of Mathematics, Kyoto University, Kitashirakawa Oiwake-cho, Sakyo-ku, Kyoto 606-8502, Japan}
\email{ichino@math.kyoto-u.ac.jp}
\author{Kartik Prasanna}
\address{Department of Mathematics, University of Michigan, 2074 East Hall, 530 Church Street, Ann Arbor, MI 48109-1043, USA}
\email{kartikp@umich.edu}

\begin{document}

\begin{abstract}
For a prime $p$ and integers $n \geq 2$ and $m \geq 1$, we realize the trivial representation of the group scheme $\GL_n$ over $\Z/p^m\Z$ as a subquotient of a direct sum of reductions of harmonic lattices in nontrivial irreducible representations.
The proof reduces to establishing supercongruences for hypergeometric polynomials.
When $p \geq n$, we extend the result to arbitrary stable lattices in the same representations, using a multiplicity-one result in characteristic $p$.
\end{abstract}

\maketitle

\section{Introduction}

\subsection{Motivation and main results}

Representations over finite rings arise naturally in the study of $p$-adic modular forms. 
For example, vector-valued Siegel modular forms of genus $n$ take values in algebraic representations of $\GL_n$, and successive approximations modulo $p^m$ lead us to study representations over $\Z/p^m \Z$. 
Our previous work \cite{ip} in this setting was motivated by the search for an explicit overconvergent solution of a $p$-adic differential equation associated to the Gauss-Manin connection on a Siegel modular variety of genus two. 
The strategy required us to realize the trivial representation modulo arbitrary powers of $p$ as a subquotient of representations of higher rank.

In characteristic zero, complete reducibility rules out any nontrivial realization of this kind.
By contrast, after reduction modulo $p$, a lattice in a nontrivial irreducible representation can have the trivial representation as a composition factor.
However, modulo $p^m$ with $m>1$, we impose the additional requirement that a subquotient with trivial action be free of rank one over $\Z / p^m \Z$.
This makes the problem more subtle, since subquotients of free modules need not be free.
In \cite{ip}, we established the existence of such subquotients for representations of the finite group $\GL_2(\Z / p^m \Z)$ when $p$ is odd.
The purpose of this paper is to extend this result to $\GL_n$ in the setting of representations of group schemes.

More precisely, fix an integer $n \geq 2$ and put $G = \GL_n$ (viewed as a group scheme over $\Z$).
For an integer $k \geq 0$, let $V_k$ be the $\Z$-module of polynomials $f \in \Z[x_1,\ldots,x_n,y_1,\ldots,y_n]$ which are homogeneous of degree $k$ in each of $x=(x_1,\ldots,x_n)$ and $y=(y_1,\ldots,y_n)$ and which satisfy
\[
 \sum_{i=1}^n \frac{\partial^2 f}{\partial x_i \partial y_i} = 0.
\]
We call $V_k$ the harmonic lattice and define an action of $G$ on $V_k$ by $(gf)(x,y)=f({}^t\!g x,g^{-1}y)$.
For a commutative ring $R$, put $G_R = G \otimes_\Z R$ and $V_{k,R} = V_k \otimes_\Z R$.
Then the $G_\Q$-module $V_{k,\Q}$ is irreducible and has highest weight $(k,0,\ldots,0,-k)$.
For example, when $n=2$, we have $V_{k,\Q} \simeq \Sym^{2k}(\Q^2) \otimes {\det}^{-k}$.
Fix a prime $p$ and an integer $m \geq 1$, and put $R_m = \Z / p^m \Z$.
Let
\[
 0 = k_0 < k_1 < \cdots < k_r < \cdots
\]
be the nonnegative integers obtained by retaining finitely many of the nonzero digits in the $p$-adic expansion of $-n+1$ and replacing all other digits by zero.
For example, when $p \geq n$, we have
\[
 k_1 = p-n+1, \quad
 k_2 = p^2 - p, \quad
 k_3 = p^2-n+1, \ldots.
\]

Our main results are as follows (see Theorems \ref{thm:harmonic} and \ref{thm:stable-lattices}).

\begin{introthm}
The trivial $G_{R_m}$-module $R_m$ appears in 
\[
 \bigoplus_{r=1}^{2^m-1}V_{k_r,R_m}
\]
as a subquotient.
Moreover, if $p \geq n$, then the same assertion holds with $V_{k_r,R_m}$ replaced by $\Lambda_r / p^m \Lambda_r$ for any choice of $G_{\Z_p}$-stable lattices $\Lambda_r$ in $V_{k_r,\Q_p}$.
\end{introthm}

We remark that, when $n=2$, the second assertion recovers the result of \cite{ip} for odd $p$ and extends it to $p=2$, after passing to the action of the finite group $\GL_2(R_m)$.

\subsection{The case of harmonic lattices}

To prove the first assertion, it suffices to express the constant function $1 \in R_m[G]$ as a sum of matrix coefficients of the representations $V_{k_r,R_m}$ for $1 \leq r<2^m$ (see Lemma \ref{lem:coefficient-subquotient}).
For this purpose, we consider the realization of the representations $V_{k,\C}$ in the coordinate ring $\C[G/H]$ of the symmetric space $G_\C/H_\C$, where $H = \GL_1 \times \GL_{n-1}$ is the block-diagonal subgroup of $G$.
This space is the algebraic counterpart of the compact symmetric space
\[
 \mathrm{U}(n) / (\mathrm{U}(1) \times \mathrm{U}(n-1)) \simeq \mathbb{P}^{n-1}(\C).
\]
By \cite[\S 12.3.3]{goodman-wallach}, $V_{k,\C}$ appears in $\C[G/H]$ with multiplicity one.
Equivalently, the spaces of $H_\C$-invariant vectors $V_{k,\C}^{H_\C}$ and $(V_{k,\C}^*)^{H_\C}$ are one-dimensional.
Hence the $H_\C$-bi-invariant matrix coefficient of $V_{k,\C}$ is unique up to scalar.

In \S \ref{sec:harmonic}, we normalize these matrix coefficients integrally by choosing vectors in $V_k^H$ and $(V_k^*)^H$.
The resulting matrix coefficients are expressed in terms of hypergeometric polynomials
\[
 P_k(z) = \binom{n+k-2}{k} {}_2F_1(-k,n+k-1;n-1;z) \in \Z[z].
\]
Noting that $P_0 = 1$, we obtain the desired identity of matrix coefficients from the congruence
\[
 \sum_{r=0}^{2^m-1} (-1)^{r+k_r} P_{k_r}(z) \equiv0 \mod p^m
\]
(see Proposition \ref{prop:hypergeometric-congruence}).
In \S \ref{sec:congruences}, we prove this congruence by adapting Gonzalez's argument \cite{gonzalez}.
Writing out the coefficients of $P_{k_r}(z)$, we reduce it to proving congruences for binomial coefficients modulo $p^m$.
We derive these from congruences for $q$-binomial coefficients modulo cyclotomic polynomials, using the $q$-Lucas congruence and specializing at $q=1$.

\subsection{The case of arbitrary lattices}

Suppose that $p \geq n$.
In \S \ref{sec:lattices}, we use a change-of-lattices lemma to deduce the second assertion from the first under the multiplicity-one assumption
\[
 [V_{k_r,\F_p}:\F_p] = 1
\]
for all $r \geq 0$ (see Lemma \ref{lem:lattice-independence}).
In \S \ref{sec:multiplicity}, we prove this multiplicity-one statement by induction on $r$.
The initial cases follow from the Jantzen sum formula, and the general case follows from a recurrence for the multiplicities together with the linkage principle.

\subsection*{Acknowledgments}

A.I. was partially supported by JSPS KAKENHI Grant Numbers 26H01998 and 26K22255.
K.P. was partially supported by NSF grant DMS 2301507. 

\subsection*{AI disclosure}

This paper arose from trying to generalize the result of our previous paper \cite{ip} from $\GL_2$ to $\GL_n$.
We posed this problem to ChatGPT (GPT-5.6 Sol and subsequently GPT-6 Astra) and entrusted the research to it.
The model initially proposed a conjecture with a different choice of weights that did not work in general, but then revised it to the present form and developed the proofs, including those of the intermediate results.
The final proof crucially uses Gonzalez's work \cite{gonzalez}, which simplified our original argument in \cite{ip} and appeared on the arXiv during this project.
Although we were aware of this paper and its potential relevance, the model itself incorporated this work into the proof.
The research was carried out from late July to early October 2026, during which our role was mainly to encourage the model to continue its investigation.
We also asked ChatGPT to prepare a preliminary version of the manuscript.
We checked the mathematical arguments and revised the exposition, with further assistance from ChatGPT.

\section{Congruences for harmonic lattices}\label{sec:harmonic}

In this section, we state the main theorem for harmonic lattices and reduce its proof to congruences for hypergeometric polynomials.

\subsection{Representations}

Fix an integer $n \geq 2$ and let $G = \GL_n$ be the general linear group scheme over $\Z$.
For a commutative ring $R$, put $G_R = G \otimes_\Z R$ and write $R[G]$ for its coordinate ring.
In this paper, we understand representations of $G_R$ in the sense of group schemes.
We identify $\Z^n$ with the character lattice of the diagonal torus and take highest weights with respect to the upper triangular Borel subgroup.
Let 
\[
 \theta = (1,0,\ldots, 0, -1)
\]
be the highest root.
For a $\Z$-module $M$, put $M_R = M \otimes_{\Z} R$.
For an $R$-module $M$, put $M^* = \Hom_R(M,R)$.

For an integer $k \geq 0$, we define $\cP_k$ as the $\Z$-submodule of $\Z[x_1,\ldots,x_n,y_1,\ldots,y_n]$ consisting of homogeneous polynomials of total degree $2k$ and of degree $k$ in each of $x = (x_1,\ldots,x_n)$ and $y = (y_1,\ldots,y_n)$.
We define an action of $G$ on $\cP_k$ by 
\[
 (gf)(x,y) = f({}^t \! g x, g^{-1} y)
\]
for any commutative ring $R$, $g \in G(R)$, and $f \in \cP_{k,R}$, where we regard $x,y$ as column vectors.
Put
\[
 \cD = \sum_{i=1}^n \frac{\partial^2}{\partial x_i \partial y_i}.
\]
Then this differential operator gives a $G$-equivariant map
\[
 \cD : \cP_k \rightarrow \cP_{k-1}, 
\]
where we interpret $\cP_{-1} = 0$.
Let $V_k$ be the kernel of this map.
Then $V_k$ and $\cP_k/V_k$ are finite free over $\Z$.
Since $\cP_k/V_k$ is free, the natural map $V_{k,R} \rightarrow \cP_{k,R}$ is injective for any $R$.
Moreover, since $\cD$ is $G$-equivariant and $\Z[G]$ is flat over $\Z$, $V_k$ is a $G$-submodule of $\cP_k$ (see \cite[I.2.9(3)]{jantzen}); explicitly, $V_{k,R}$ (viewed as an $R$-submodule of $\cP_{k,R}$) is stable under the action of $G(R)$ for any $R$.

\begin{lem}\label{lem:harmonic-irreducibility}
The $G_{\Q}$-module $V_{k,\Q}$ is absolutely irreducible and has highest weight $k \theta$.
\end{lem}

\begin{proof}
For $f \in \cP_{k-1,\Q}$, put
\[
 \tilde{f} = \sum_{j=1}^k (-1)^{j-1} \frac{(n+2k-j-2)!}{j! (n+2k-2)!} q^j \cD^{j-1}(f) \in \cP_{k,\Q},
\]
where 
\[
 q = \sum_{i=1}^n x_i y_i.
\]
Since $\cD(qh) = (n+2i)h + q \cD(h)$ for $h \in \cP_{i,\Q}$, a direct computation shows that $\cD(\tilde{f}) = f$.
Hence the map
\[
 \cD : \cP_{k,\Q} \rightarrow \cP_{k-1,\Q}
\]
is surjective.
Since $\Q$ is flat over $\Z$, $V_{k,\Q}$ is the kernel of this map and 
\[
 \dim_\Q V_{k,\Q} = \binom{n+k-1}{k}^2 - \binom{n+k-2}{k-1}^2
 = \frac{n+2k-1}{n-1} \binom{n+k-2}{n-2}^2.
\]
On the other hand, $x_1^k y_n^k$ belongs to $V_{k,\Q}$ and is a highest weight vector of weight $k \theta$.
Comparing the dimension above with the Weyl dimension formula, we deduce that $V_{k,\overline{\Q}}$ is irreducible.
This completes the proof.
\end{proof}

\subsection{The trivial representation as a subquotient}

Fix a prime $p$ and an integer $m \geq 1$.
Put $R_m = \Z/p^m \Z$.
Write
\[
 -n+1 = \sum_{i \ge 0} a_i p^{e_i}
\]
in $\Z_p$, where $0 \leq e_0 < e_1 < \cdots$ and $1 \leq a_i < p$.
For example, when $p \geq n$, we have
\[
 e_i = i, \quad
 a_i = 
 \begin{cases}
  p-n+1 & \text{if $i=0$;} \\
  p-1 & \text{if $i \geq 1$.}
 \end{cases}
\]
For an integer $r \ge 0$, write $r = \sum_{i \ge 0} r_i 2^i$ with $r_i \in \{ 0,1 \}$ and put
\[
 k_r = \sum_{i \ge 0} r_i a_i p^{e_i}.
\]

\begin{thm}\label{thm:harmonic}
The trivial $G_{R_m}$-module $R_m$ appears in
\[
 \bigoplus_{r=1}^{2^m-1}V_{k_r,R_m}
\]
as a subquotient.
\end{thm}

\subsection{Reduction to matrix coefficients}

We first reduce Theorem \ref{thm:harmonic} to an identity of matrix coefficients.

\begin{lem}\label{lem:coefficient-subquotient}
Let $R$ be a commutative ring and $V$ a $G_R$-module.
Assume that there exist $v \in V$ and $\ell \in V^*$ such that the matrix coefficient $g \mapsto \ell(gv)$ is the constant function $1 \in R[G]$.
Then the trivial $G_R$-module $R$ appears in $V$ as a subquotient.
\end{lem}

\begin{proof}
Define a $G_R$-equivariant map $\phi: V \rightarrow R[G]$ by
\[
 \phi(w)(g)=\ell(gw),
\]
where $G_R$ acts on $R[G]$ by right translation.
By assumption, its image contains $R$.
Put $V' = \phi^{-1}(R)$ and $V'' = \ker(\phi)$.
Then $V'$ and $V''$ are $G_R$-submodules of $V$ by the flatness of $R[G]$ over $R$.
Since $V'/V'' \simeq R$, the assertion follows.
\end{proof}

In the next subsection, we construct $v_k \in V_k$ and $\ell_k \in V_k^*$ for all $k \geq 0$, independently of $p$ and $m$, with the following properties.
Define a matrix coefficient $f_k \in \Z[G]$ by $f_k(g) = \ell_k(g v_k)$.
Then $f_0 = 1$ and
\begin{equation}\label{eq:harmonic-coefficient-congruence}
 \sum_{r=0}^{2^m-1} (-1)^{r+k_r}f_{k_r} \equiv 0 \mod p^m.
\end{equation}
Given such a construction, Lemma \ref{lem:coefficient-subquotient} implies Theorem \ref{thm:harmonic}.

\subsection{Reduction to hypergeometric polynomials}\label{subsec:hypergeometric}

Let $H = \GL_1 \times \GL_{n-1}$ and regard it as a block-diagonal subgroup of $G$.
For $k \ge 0$, we write $V_k^H$ for the submodule of $H$-invariant vectors in $V_k$ (see \cite[I.2.10]{jantzen}).
Define $H$-invariant polynomials $s,t$ by
\[
 s = x_1y_1, \quad
 t = \sum_{i=2}^n x_i y_i.
\]
Put
\[
 v_k = \sum_{j=0}^k (-1)^j \binom{k}{j} \binom{n+k-2}{k-j} s^{k-j} t^j.
\]

\begin{lem}
The $\Z$-module $V_k^H$ is free of rank one and generated by $v_k$.
\end{lem}

\begin{proof}
We first determine $\cP_{k,\Q}^{H_{\Q}}$.
Since
\[
 \Q[x_1,\ldots,x_n,y_1,\ldots,y_n]^{H_\Q} \simeq
 \Q[x_1,y_1]^{\GL_{1,\Q}} \otimes_\Q 
 \Q[x_2,\ldots,x_n,y_2,\ldots,y_n]^{\GL_{n-1,\Q}}
\]
and $\Q[x_1,y_1]^{\GL_{1,\Q}} = \Q[s]$, we have
\[
 \cP_{k,\Q}^{H_{\Q}} \simeq
 \bigoplus_{j=0}^k \Q s^{k-j} \otimes_\Q (\cP'_{j,\Q})^{\GL_{n-1,\Q}},
\]
where $\cP'_j$ is the $\Z$-submodule of $\Z[x_2,\ldots,x_n,y_2,\ldots,y_n]$ defined in the same way as $\cP_j$.
We have an isomorphism of $\GL_{n-1,\Q}$-modules
\[
 \cP'_{j,\Q} \simeq\Sym^j(\Q^{n-1}) \otimes_\Q \Sym^j(\Q^{n-1})^*.
\]
Since $\Sym^j(\Q^{n-1})$ is absolutely irreducible, Schur's lemma implies that $(\cP'_{j,\Q})^{\GL_{n-1,\Q}}$ is one-dimensional and spanned by $t^j$.
Hence 
\[
 \cP_{k,\Q}^{H_{\Q}} = \bigoplus_{j=0}^k \Q s^{k-j} t^j.
\]

We next determine $V_{k,\Q}^{H_{\Q}}$.
For $f \in \cP_{k,\Q}^{H_{\Q}}$, write 
\[
 f=\sum_{j=0}^k c_js^{k-j} t^j
\]
with $c_j \in \Q$.
Since 
\[
 \cD(f) = s \frac{\partial^2 f}{\partial s^2} + \frac{\partial f}{\partial s}
 + t \frac{\partial^2 f}{\partial t^2} + (n-1)\frac{\partial f}{\partial t},
\]
$f$ belongs to $V_{k,\Q}^{H_{\Q}}$ if and only if
\[
 (k-j)^2c_j+(j+1)(n+j-1)c_{j+1}=0 
\]
for all $0\leq j<k$.
These equations imply that $V_{k,\Q}^{H_{\Q}}$ is one-dimensional and spanned by $v_k$.

Finally, we determine $V_k^H$.
By the calculation above, $V_k^H$ is free of rank one and contains $v_k$.
Since the coefficient of $x_2^k y_2^k$ in $v_k$ is $(-1)^k$, we have $V_k^H = \Z v_k$.
This completes the proof.
\end{proof}

Define $\ell_k \in V_k^*$ by
\[
 \ell_k(v) = v(\mathbf{e},\mathbf{e}),
\]
where $\mathbf{e} = (1,0,\ldots,0) \in \Z^n$.
Note that $\ell_k$ is $H$-invariant. 
Let $f_k$ be the matrix coefficient given by 
\[
 f_k(g) = \ell_k(g v_k) = v_k(g_{11}, \ldots, g_{1n}, (g^{-1})_{11}, \ldots, (g^{-1})_{n1}).
\]
Define $P_k \in \mathbb{Z}[z]$ by substituting $s = 1-z$ and $t=z$ in the definition of $v_k$:
\[
 P_k(z) = \sum_{j=0}^k(-1)^j \binom{k}{j} \binom{n+k-2}{k-j} (1-z)^{k-j} z^j.
\]
Then we have
\[
 f_k(g) = P_k(1-g_{11}(g^{-1})_{11}),
\]
noting that $g_{11} (g^{-1})_{11} + \cdots + g_{1n}(g^{-1})_{n1} = 1$.
We remark that
\[
 P_k(z) = \binom{n+k-2}{k} {}_2F_1(-k,n+k-1;n-1;z),
\]
where ${}_2F_1(a,b;c;z)$ denotes the hypergeometric function.

\begin{lem}\label{lem:hypergeometric-coefficients}
We have
\[
 P_k(z) = \sum_{j=0}^k(-1)^j \binom{k}{j} \binom{n+k+j-2}{k} z^j.
\]
\end{lem}

\begin{proof}
For $0 \leq j \leq k$, the coefficient of $z^j$ in $P_k$ is 
\begin{align*}
 (-1)^j \sum_{i=0}^j \binom{k}{i} \binom{n+k-2}{k-i} \binom{k-i}{j-i}
 & = (-1)^j \binom{k}{j} \sum_{i=0}^j \binom{j}{i} \binom{n+k-2}{k-i} \\
 & = (-1)^j \binom{k}{j} \binom{n+k+j-2}{k},
\end{align*}
where the second equality follows from Vandermonde's convolution.
This completes the proof.
\end{proof}

We now state a key congruence for the polynomials $P_k$.

\begin{prop}\label{prop:hypergeometric-congruence}
We have
\[
 \sum_{r=0}^{2^m-1} (-1)^{r+k_r} P_{k_r}(z) \equiv 0 \mod{p^m}.
\]
\end{prop}

This congruence implies \eqref{eq:harmonic-coefficient-congruence} and hence Theorem \ref{thm:harmonic}.
The proof of Proposition \ref{prop:hypergeometric-congruence} will be given in \S \ref{sec:congruences}.

\section{Congruences for hypergeometric polynomials}\label{sec:congruences}

In this section, we prove Proposition \ref{prop:hypergeometric-congruence} by adapting Gonzalez's argument \cite{gonzalez}.
For integers $a,b \geq 0$, let $\qbinom{a}{b} \in \Z[q]$ be the $q$-binomial coefficient given by
\[
 \qbinom{a}{b} = \prod_{i=1}^b \frac{1 - q^{a-i+1}}{1 - q^i}, 
\]
which specializes to $\binom{a}{b}$ at $q=1$.
For an integer $d \ge 1$, let $\Phi_d(q) \in \Z[q]$ be the $d$-th cyclotomic polynomial.
Then the $q$-Lucas congruence \cite[Proposition 2.2]{desarmenien} states that
\begin{equation}\label{eq:q-lucas}
 \qbinom{ad+u}{bd+v} \equiv \binom{a}{b}\qbinom{u}{v} \mod \Phi_d(q)
\end{equation}
for $a,b \geq 0$, $d \geq 1$, and $0 \leq u,v < d$.

Fix an integer $n \geq 2$ and a prime $p$, and define $k_r = \sum_{i \ge 0} r_i a_i p^{e_i}$ for $r \geq 0$ as in \S \ref{sec:harmonic}.
We have the following variant of \cite[Corollary 2.5]{gonzalez}.

\begin{lem}\label{lem:q-binomial-congruence}
Let $m,e \geq 1$ be integers and put $s = p^e-n+1$.
Assume that $s \geq k_{2^m-1}$.
Then 
\[
 \sum_{r=0}^{2^m-1}(-1)^r \qbinom{k_r}{j} \qbinom{s-j}{k_r} \equiv 0
 \mod \prod_{t=0}^{m-1} \Phi_{p^{e_t+1}}(q)
\]
for $0 \leq j \leq k_{2^m-1}$.
\end{lem}

\begin{proof}
By the irreducibility of cyclotomic polynomials, it suffices to prove the congruence modulo each factor.
Fix $0 \leq t < m$ and $0 \leq j \leq k_{2^m-1}$, and put $d=p^{e_t+1}$.
For $0 \leq r < 2^m$, write
\[
 s = ad+u, \quad
 k_r = bd+v, \quad
 j = cd+w
\]
with $0 \leq u,v,w < d$.
Since $p^e = s+n-1 > k_{2^m-1} \geq p^{e_t}$, we have
\[
 u = \sum_{i=0}^t a_i p^{e_i}, \quad
 v = \sum_{i=0}^t r_i a_i p^{e_i},
\]
so that $u \geq v$.
Put
\[
 \tilde{r} = \sum_{i=0}^t (1-r_i) 2^i + \sum_{i>t} r_i 2^i.
\]
Then 
\[
 k_{\tilde{r}} = bd + (u-v), \quad
 (-1)^{\tilde{r}} = -(-1)^r.
\]
Since the map $r \mapsto \tilde{r}$ is an involution on $\{0,1,\ldots, 2^m-1\}$ without fixed points, it remains to show that
\[
 \qbinom{k_r}{j} \qbinom{s-j}{k_r}
\]
is unchanged modulo $\Phi_d(q)$ under this involution.

If $u<w$, then $v < w$ and $u-v < w$, so that 
\begin{align*}
 \qbinom{k_r}{j} & \equiv \binom{b}{c} \qbinom{v}{w} = 0 \mod \Phi_d(q), \\
 \qbinom{k_{\tilde{r}}}{j} & \equiv \binom{b}{c} \qbinom{u-v}{w} = 0 \mod \Phi_d(q)
\end{align*}
by \eqref{eq:q-lucas}.
If $u \geq w$, then 
\[
 s-j = (a-c)d + (u-w),
\]
and 
\begin{align*}
 \qbinom{k_r}{j} \qbinom{s-j}{k_r} & \equiv
 \binom{b}{c} \binom{a-c}{b}
 \qbinom{v}{w} \qbinom{u-w}{v} \mod \Phi_d(q), \\
 \qbinom{k_{\tilde{r}}}{j} \qbinom{s-j}{k_{\tilde{r}}} & \equiv
 \binom{b}{c} \binom{a-c}{b}
 \qbinom{u-v}{w} \qbinom{u-w}{u-v} \mod \Phi_d(q)
\end{align*}
by \eqref{eq:q-lucas}.
Since 
\[
 \qbinom{v}{w} \qbinom{u-w}{v} = \qbinom{u-v}{w} \qbinom{u-w}{u-v},
\]
the assertion follows.
\end{proof}

From this lemma, we deduce the following congruence for binomial coefficients.

\begin{prop}\label{prop:binomial-congruence}
For $m \geq 1$ and $j \geq 0$, we have
\[
 \sum_{r=0}^{2^m-1} (-1)^{r+k_r} \binom{k_r}{j} \binom{n+k_r+j-2}{k_r}
 \equiv 0 \mod p^m.
\]
\end{prop}

\begin{proof}
We may assume that $j \leq k_{2^m-1}$.
Since $\Phi_{p^{e_t+1}}(1) = p$, Lemma \ref{lem:q-binomial-congruence} specializes to
\[
 \sum_{r=0}^{2^m-1} (-1)^r \binom{k_r}{j} \binom{p^e-n+1-j}{k_r} \equiv 0 \mod p^m
\]
at $q=1$ for any $e \gg 0$.
Moreover, by the continuity of the function $x \mapsto \binom{x}{k_r}$ on $\Z_p$, we have
\begin{align*}
 \binom{p^e-n+1-j}{k_r} & \equiv \binom{-n+1-j}{k_r} \mod p^m \\
 & = (-1)^{k_r} \binom{n+k_r+j-2}{k_r}
\end{align*}
for any $e \gg 0$.
This yields the assertion.
\end{proof}

Proposition \ref{prop:hypergeometric-congruence} now follows immediately from Lemma \ref{lem:hypergeometric-coefficients} and Proposition \ref{prop:binomial-congruence}.

\section{Congruences for arbitrary lattices}\label{sec:lattices}

In this section, we extend Theorem \ref{thm:harmonic} to arbitrary lattices.
Recall that $n \geq 2$ and $m \geq 1$ are integers, $p$ is a prime, $G = \GL_n$, and $R_m = \Z/p^m\Z$.
For a finite-dimensional $\Q_p$-vector space $V$ and a finite free $\Z_p$-submodule $\Lambda$ of $V$, we call $\Lambda$ a lattice in $V$ if it spans $V$ over $\Q_p$.
When $V$ is a $G_{\Q_p}$-module, we say that $\Lambda$ is $G_{\Z_p}$-stable if the action of $G_{\Q_p}$ on $V$ extends to an action of $G_{\Z_p}$ on $\Lambda$.

\begin{thm}\label{thm:stable-lattices}
Assume that $p \geq n$.
For $1 \leq r < 2^m$, let $\Lambda_r$ be a $G_{\Z_p}$-stable lattice in $V_{k_r,\Q_p}$.
Then the trivial $G_{R_m}$-module $R_m$ appears in
\[
 \bigoplus_{r=1}^{2^m-1} \Lambda_r / p^m \Lambda_r
\]
as a subquotient.
\end{thm}

\subsection{Change of lattices}

We begin with a key lemma for the proof of Theorem \ref{thm:stable-lattices}.
For a finite-dimensional $G_{\F_p}$-module $M$ and a simple $G_{\F_p}$-module $L$, we write $[M:L]$ for the multiplicity of $L$ in the semisimplification of $M$.
We use analogous notation for representations of other group schemes over fields.

\begin{lem}\label{lem:lattice-independence}
For each $i$ in a finite set, let $W_i$ be a finite-dimensional $G_{\Q_p}$-module.
Let $L_i,L'_i$ be $G_{\Z_p}$-stable lattices in $W_i$ and assume that 
\[
 [L_i / p L_i : \F_p]=1
\]
for all $i$, where $\F_p$ denotes the trivial $G_{\F_p}$-module.
If the trivial $G_{R_m}$-module $R_m$ appears in $\bigoplus_i L_i / p^m L_i$ as a subquotient, then it also appears in $\bigoplus_i L'_i / p^m L'_i$ as a subquotient.
\end{lem}

\begin{proof}
Put $V = \bigoplus_i L_i / p^m L_i$ and assume that $R_m$ appears in $V$ as a subquotient.
Choose a $G_{R_m}$-submodule $U$ of $V$, a $G_{R_m}$-equivariant surjection $\alpha: U \rightarrow R_m$, and a vector $u \in U$ such that $\alpha(u) = 1$.
Since $R_m$ is self-injective, $\alpha$ extends to an $R_m$-linear form $\beta \in V^*$.
Lift $u$ and $\beta$ to $(w_i) \in \bigoplus_i L_i$ and $(\ell_i) \in \bigoplus_i L_i^*$, respectively. 
Then 
\[
 \sum_i \ell_i(g w_i) = \beta(gu) = \alpha(gu) = \alpha(u) = 1 
\]
in $R_m[G]$.

Put $M = \Z_p \oplus \bigoplus_i (L_i \oplus L'_i)$, where $\Z_p$ denotes the trivial $G_{\Z_p}$-module.
We regard $M$ as a module over the algebra $\Dist(G_{\Z_p})$ of distributions supported at the identity (see \cite[I.7]{jantzen}) and define an algebra $A$ as the image of the natural map $\Dist(G_{\Z_p}) \rightarrow \End_{\Z_p}(M)$.
Then $A$ is finite free over $\Z_p$ and equipped with a surjection $A \rightarrow \Z_p$ induced by restriction from $M$ to $\Z_p$.
By reduction modulo $p$, we obtain a finite-dimensional $\F_p$-algebra $B=A/pA$ equipped with the induced surjection $B \rightarrow \F_p$.
Via this surjection, we regard $\F_p$ as a simple $B$-module.
Since $G_{\Z_p}$ is smooth, we have a natural isomorphism $\Dist(G_{\Z_p}) \otimes_{\Z_p} \F_p \simeq \Dist(G_{\F_p})$ (see \cite[I.7.4]{jantzen}), which gives a surjection $\Dist(G_{\F_p}) \rightarrow B$.
By construction, the resulting $\Dist(G_{\F_p})$-action on $\F_p$ agrees with that coming from the trivial $G_{\F_p}$-module.
Moreover, for finite-dimensional $G_{\F_p}$-modules, passing to the corresponding $\Dist(G_{\F_p})$-modules preserves submodules and multiplicities (see \cite[I.7.15 and I.7.16]{jantzen}).
Hence, by assumption, the multiplicity of $\F_p$ in $L_i/p L_i$ as a $B$-module is also one for all $i$.

Let $\rad B$ be the Jacobson radical of $B$.
Then the surjection $B \rightarrow \F_p$ identifies $\F_p$ with a direct factor of the semisimple algebra $B/\rad B$.
Choose an idempotent $\bar{e} \in B$ whose image in $B/\rad B$ is $1$ in this factor and $0$ in all other factors, and lift $\bar{e}$ to an idempotent $e \in A$.
These idempotents exist since $\rad B$ is nilpotent and $A$ is $p$-adically complete (see \cite[I.3.15]{jantzen}).
Since the image of $e$ under $A \rightarrow \Z_p$ is an idempotent lifting $1 \in \F_p$, $e$ acts as the identity on the summand $\Z_p$ of $M$.
Also, since simple $B$-modules are annihilated by $\rad B$, $\bar{e}$ acts as the identity on $\F_p$ and as zero on any other simple $B$-module.
Moreover, the functor $N \mapsto \bar{e} N$ from $B$-modules to $\F_p$-vector spaces is exact.
Applying it to a composition series of the $B$-module $L_i/pL_i$, in which $\F_p$ appears exactly once, we obtain
\[
 \dim_{\F_p} \bar{e} (L_i/pL_i) = 1
\]
for all $i$.
Since $e$ is idempotent, $eL_i$ is a direct summand of $L_i$ as a $\Z_p$-module.
Hence $(eL_i) / p(eL_i) \simeq \bar{e}(L_i/pL_i)$, so that $eL_i$ has rank one.
Also, the actions of $e$ on $L_i$ and $L'_i$ come from the same element in $\Dist(G_{\Z_p})$ and hence extend to the same endomorphism of $W_i$.
In particular, $eL_i$ and $eL'_i$ span the same $\Q_p$-vector subspace of $W_i$, so that $eL'_i$ also has rank one.

Choose $\delta \in \Dist(G_{\Z_p})$ lifting $e$.
Then $\delta$ acts as the identity on the summand $\Z_p$ of $M$, so that $\delta(1) = 1$ (see \cite[I.7.11(5)]{jantzen}).
Applying $\delta$ in each of the variables $g_1$ and $g_2$ to the identity $\sum_i \ell_i(g_1 g g_2 w_i) = 1$ in $R_m[G \times G \times G]$, we obtain
\[
 \sum_i \ell_i(ege w_i) = 1
\]
in $R_m[G]$.
Since $eL_i$ is free of rank one, there exists $\Phi_i \in \Z_p[G]$ such that
\[
 ege = \Phi_i(g)e
\]
on $L_i$.
Thus, putting $c_i = \ell_i(ew_i) \in \Z_p$, we have 
\[
 \sum_i c_i \Phi_i(g) = 1
\]
in $R_m[G]$.
Also, after extending scalars to $\Q_p$, the identity $ege = \Phi_i(g)e$ holds on $W_i$ and hence on $L'_i$.
Choose a generator $w'_i$ of $e L'_i$ and define $\ell'_i \in (L'_i)^*$ by $ex = \ell'_i(x) w'_i$ for $x \in L'_i$.
Since $ew'_i = w'_i$, we have
\[
 \Phi_i(g) w'_i = eg w'_i = \ell'_i(g w'_i) w'_i,
\]
so that $\Phi_i(g) = \ell'_i(g w'_i)$.
Consequently, 
\[
 \sum_i c_i \ell'_i(gw'_i) = 1
\]
in $R_m[G]$.
This, together with Lemma \ref{lem:coefficient-subquotient}, yields the assertion.
\end{proof}

\subsection{Proof of Theorem \ref{thm:stable-lattices}}

Assume that $p \geq n$.
For $1 \leq r<2^m$, put
\[
 W_r = V_{k_r,\Q_p}, \quad
 L_r = V_{k_r,\Z_p}, \quad
 L'_r = \Lambda_r,
\]
so that $L_r, L'_r$ are $G_{\Z_p}$-stable lattices in $W_r$ and $L_r / p^m L_r \simeq V_{k_r,R_m}$.
In \S \ref{sec:multiplicity}, we will show that
\begin{equation}\label{eq:lattice-multiplicity}
 [L_r / p L_r : \F_p] = 1.
\end{equation}
Also, by Theorem \ref{thm:harmonic}, the trivial $G_{R_m}$-module $R_m$ appears in $\bigoplus_{r=1}^{2^m-1}L_r/p^mL_r$ as a subquotient.
Hence Theorem \ref{thm:stable-lattices} follows from Lemma \ref{lem:lattice-independence}.

\section{Multiplicity one}\label{sec:multiplicity}

In this section, we assume that $p \geq n$ and prove \eqref{eq:lattice-multiplicity}, which completes the proof of Theorem \ref{thm:stable-lattices}.

\subsection{Reduction to Weyl modules}

Let $\Bbbk$ be an algebraically closed field of characteristic $p$.
Let $B^-$ be the lower triangular Borel subgroup of $G$.
For $\lambda = (\lambda_1,\ldots,\lambda_n) \in \Z^n$, we write $\Bbbk_\lambda$ for the one-dimensional $B^-_{\Bbbk}$-module given by the character $b \mapsto \prod_{i=1}^n b_{ii}^{\lambda_i}$.
When $\lambda$ is dominant (i.e., $\lambda_1 \geq \cdots \geq \lambda_n$), we define the induced and Weyl modules of highest weight $\lambda$ by 
\[
 \nabla(\lambda) = \ind_{B^-_{\Bbbk}}^{G_{\Bbbk}} \Bbbk_\lambda, \quad
 \Delta(\lambda)=\nabla(-w_0\lambda)^*
\]
(see \cite[II.2.1 and II.2.13]{jantzen}), where $\ind$ denotes the induction functor and $w_0$ is the longest element in the Weyl group, so that $-w_0\lambda = (-\lambda_n,\ldots,-\lambda_1)$.
For example, when $n=2$, we have
\[
 \nabla(\lambda) \simeq \Sym^{\lambda_1 - \lambda_2}(\Bbbk^2) \otimes {\det}^{\lambda_2}, \quad
 \Delta(\lambda) \simeq \Gamma^{\lambda_1 - \lambda_2}(\Bbbk^2) \otimes {\det}^{\lambda_2},
\]
where $\Gamma^i$ denotes the $i$-th divided power.
Let $L(\lambda)$ be the unique simple quotient of $\Delta(\lambda)$ (see \cite[II.2.14(1)]{jantzen}).
Then $\lambda \mapsto L(\lambda)$ is a bijection between dominant weights and isomorphism classes of simple $G_{\Bbbk}$-modules (see \cite[II.2.7]{jantzen}).

\begin{prop}\label{prop:weyl-multiplicity}
For $r \ge 0$, we have
\[
 [\Delta(k_r \theta) : L(0)] = 1.
\]
\end{prop}

We first deduce \eqref{eq:lattice-multiplicity} from this proposition.
We compare the harmonic lattice with the Weyl lattice, noting that neither $\Delta(k\theta)$ nor $\nabla(k\theta)$ is necessarily isomorphic to $V_{k,\Bbbk}$.
(For example, when $n=2$ and $k = k_2 = p^2-p$, neither $\Delta(k\theta)$ nor $\nabla(k\theta)$ has a nonzero $G_\Bbbk$-invariant vector, but $V_{k,\Bbbk}$ has one, namely the image of the vector $v_k$ defined in \S \ref{subsec:hypergeometric}.)
Take $\Bbbk = \overline{\F}_p$ and recall that $L_r = V_{k_r,\Z_p}$.
By Lemma \ref{lem:harmonic-irreducibility}, $V_{k_r,\Q}$ is irreducible and has highest weight $k_r\theta$.
Also, there exists a $G_{\Z_p}$-stable lattice $L_r^\circ$ in $V_{k_r,\Q_p}$ such that
\[
 (L_r^\circ / p L_r^\circ) \otimes_{\F_p} \overline{\F}_p \simeq \Delta(k_r \theta)
\]
(see \cite[II.8.3]{jantzen}).
Since $L_r$ and $L_r^\circ$ are $G_{\Z_p}$-stable lattices in the same $G_{\Q_p}$-module, we have
\[
 [L_r/pL_r : \F_p] = [L_r^\circ / pL_r^\circ : \F_p]
\]
(see \cite[I.10.7]{jantzen}).
Moreover, since $G_{\F_p}$ is split, simple $G_{\F_p}$-modules are absolutely simple (see \cite[II.2.9]{jantzen}) and hence 
\[
 [L_r^\circ / pL_r^\circ : \F_p]
 = [(L_r^\circ / pL_r^\circ) \otimes_{\F_p} \overline{\F}_p : \overline{\F}_p]
 = [\Delta(k_r\theta):L(0)].
\]
Thus $[L_r/pL_r : \F_p] = [\Delta(k_r\theta):L(0)]$, and \eqref{eq:lattice-multiplicity} follows from Proposition \ref{prop:weyl-multiplicity}.

The rest of this section is devoted to the proof of Proposition \ref{prop:weyl-multiplicity}.

\subsection{Initial values and linkage}

From now on, we write $G = G_{\Bbbk}$ and $B^- = B^-_{\Bbbk}$ for simplicity.
Put $d = p-n+1 \ge 1$ and $\rho = (n-1,n-2,\ldots,0) \in \Z^n$.
Let $\chi$ be the Euler characteristic given by 
\[
 \chi(\lambda) = \sum_{i \ge 0} (-1)^i \ch R^i \ind_{B^-}^G \Bbbk_\lambda
\]
for $\lambda \in \Z^n$ (see \cite[II.5.7]{jantzen}), where $\ch$ denotes the formal character and $R^i \ind_{B^-}^G$ is the $i$-th right derived functor of $\ind_{B^-}^G$.
For an integer $k \geq 0$, put
\[
 \mu(k) = [\Delta(k \theta) : L(0)].
\]

\begin{lem}\label{lem:multiplicity-base-linkage}
We have $\mu(0) = \mu(d) = 1$.
Moreover, if $\mu(k) \ne 0$, then $k \equiv 0$ or $d \mod p$.
\end{lem}

\begin{proof}
Since $\Delta(0) \simeq L(0)$, we have $\mu(0) = 1$.
Let 
\[
 \Delta(d \theta) = \Delta(d\theta)^0 \supset \Delta(d\theta)^1 \supset \Delta(d\theta)^2 \supset \cdots
\]
be the Jantzen filtration (see \cite[II.8.19]{jantzen}).
Then $\Delta(d\theta) / \Delta(d\theta)^1 \simeq L(d\theta)$ and the Jantzen sum formula
\[
 \sum_{i>0} \ch\Delta(d\theta)^i = \sum_\alpha \sum_j v_p(jp) \chi(s_{\alpha,jp}\cdot d\theta)
\]
holds, where $\alpha$ runs over positive roots, $j$ runs over positive integers such that $jp < \langle d\theta + \rho, \alpha^\vee \rangle$, $v_p$ is the $p$-adic valuation, and $s_{\alpha,jp}$ is the affine reflection whose dot action is given by 
\[
 s_{\alpha,jp} \cdot \lambda = \lambda - (\langle \lambda+\rho, \alpha^\vee \rangle-jp) \alpha
\]
(see \cite[II.6.1]{jantzen}).
For $\alpha \ne \theta$, we have $\langle \theta, \alpha^\vee \rangle \le 1$, $\langle\rho,\alpha^\vee\rangle\leq n-2$, and 
\[
 \langle d\theta + \rho, \alpha^\vee \rangle \leq d+n-2 = p-1,
\]
whereas $\langle \theta, \theta^\vee \rangle = 2$, $\langle \rho, \theta^\vee \rangle=n-1$, and 
\[
 \langle d\theta + \rho, \theta^\vee \rangle = 2d+n-1 = 2p-n+1.
\]
Hence only the term with $\alpha = \theta$ and $j=1$ contributes.
Since 
\[
 s_{\theta,p} \cdot d\theta = d\theta - (p-n+1) \theta = 0 
\]
and $\chi(0) = 1$ (see \cite[II.5.9(2)]{jantzen}), we have
\[
 \sum_{i>0} \ch\Delta(d\theta)^i = 1.
\]
This shows that $\Delta(d\theta)^1$ is the trivial $G$-module.
Since the simple quotient $L(d\theta)$ is nontrivial, we obtain $\mu(d) = 1$.

Suppose that $\mu(k) \ne 0$.
Since $\Delta(k \theta)$ is indecomposable, the linkage principle (see \cite[II.6.17]{jantzen}) implies that the highest weights of its composition factors lie in a single orbit under the dot action of the affine Weyl group (see also \cite[II.7.3(1)]{jantzen}).
In particular, $k \theta$ and $0$ lie in the same orbit, so that
\[
 k \theta \equiv w \rho - \rho \mod p
\]
for some $w \in S_n$, where $S_n$ denotes the symmetric group.
Since $p \geq n$, the coordinates of $\rho$ are distinct modulo $p$.
Hence $w$ fixes all coordinates except possibly the first and last, so that $k \equiv 0$ or $-n+1 \mod p$.
This completes the proof.
\end{proof}

\subsection{A recurrence formula}

Let $P$ be the lower block-triangular parabolic subgroup of $G$ with block sizes $1,n-2,1$.
When $n=2$, we understand that the middle block is absent.
Let $R^+$ and $R_P^+$ be the sets of positive roots of $G$ and the standard Levi subgroup of $P$, respectively.
Let $G_1$ be the Frobenius kernel of $G$.
Then $G_1P$ is the inverse image of $P^{(1)}$ under the relative Frobenius morphism $G \rightarrow G^{(1)}$ (see \cite[I.9.4 and I.9.5]{jantzen}), where $(1)$ denotes Frobenius twist.
For $s \in \Z$, we can extend $s \theta$ to a character of $P$ and use $\Bbbk_{s\theta}$ also for the corresponding $P$-module.
Put
\[
 M_s = \ind_P^{G_1P} \Bbbk_{s\theta}.
\]

\begin{lem}\label{lem:finite-parabolic-character}
The $G_1P$-module $M_s$ is finite dimensional and has formal character 
\[
 \ch M_s = e^{s\theta} \prod_{\alpha\in R^+\setminus R_P^+} (1 + e^{-\alpha} + \cdots + e^{-(p-1)\alpha}).
\]
More explicitly, its weights (counted with multiplicity) are
\[
 \left( s - \sum_{i=2}^{n-1} a_i - c, a_2-b_2, \ldots, a_{n-1}-b_{n-1}, -s + \sum_{i=2}^{n-1} b_i + c \right)
\]
for all $0 \leq a_i,b_i,c < p$.
\end{lem}

\begin{proof}
Let $T$ be the diagonal torus of $G$, $U$ the unipotent radical of the upper block-triangular parabolic subgroup of $G$ with block sizes $1,n-2,1$, and $U_1$ the Frobenius kernel of $U$.
Then multiplication induces an isomorphism of schemes $U_1 \times P \simeq G_1 P$.
By restriction to $U_1$, we obtain an isomorphism of $T$-modules
\[
 M_s \simeq \Bbbk[U_1] \otimes \Bbbk_{s\theta}
\]
(see \cite[II.3.6(1)]{jantzen}), where $T$ acts on $\Bbbk[U_1]$ by $(tf)(u)=f(t^{-1}ut)$.
Since $U_1$ is a finite group scheme, $M_s$ is finite dimensional.
Moreover, we have
\[
 \Bbbk[U_1] = \Bbbk[z_\alpha : \alpha \in R^+ \setminus R_P^+] / (z_\alpha^p : \alpha \in R^+ \setminus R_P^+),
\]
where $z_\alpha$ is the coordinate corresponding to $\alpha$ and has weight $-\alpha$.
More explicitly, the monomials
\[
 \prod_{i=2}^{n-1} z_{1i}^{a_i} z_{in}^{b_i} \cdot z_{1n}^c
\]
for all $0 \leq a_i,b_i,c < p$ form a basis of $\Bbbk[U_1]$, where $z_{ij}$ is the $(i,j)$-entry coordinate.
This proves the character formula for $M_s$ and the description of its weights.
\end{proof}

For a $P$-module $V$, its Frobenius twist $V^{(1)}$ is a $P^{(1)}$-module.
We regard it as a $G_1P$-module through the quotient map $G_1P \rightarrow G_1P/G_1\simeq P^{(1)}$.
For $s, j \in \Z$, put 
\[
 m_{s,j} = [M_s:\Bbbk_{-j\theta}^{(1)}].
\]

\begin{lem}\label{lem:multiplicity-recurrence}
Let $s = 0$ or $d$.
Then $m_{s,0} = m_{s,n-2}=1$ and
\[
 \mu(s+pt) = \sum_{j=0}^{n-2} m_{s,j} \mu(t-j)
\]
for all $t \geq n-2$.
\end{lem}

\begin{proof}
For a dominant weight $\lambda$, the $G$-modules $\Delta(\lambda)$ and $\nabla(\lambda)$ have the same formal character and hence the same semisimplification (see \cite[II.5.11, Remark 2]{jantzen}).
In particular, we have
\[
 \mu(k) = [\ind_{B^-}^G \Bbbk_{k\theta} : L(0) ].
\]
For $t \geq 0$, we have an isomorphism of $P$-modules $\Bbbk_{t \theta}^{(1)}|_P \simeq \Bbbk_{pt\theta}$, which gives an isomorphism of $G_1P$-modules
\[
 M_s \otimes \Bbbk_{t\theta}^{(1)} \simeq M_{s+pt}
\]
(see \cite[I.3.6]{jantzen}).
Since $G_1P/P \simeq U_1$ is affine, induction from $P$ to $G_1P$ is exact (see \cite[I.5.13(a)]{jantzen}) and the spectral sequence for transitivity, together with the isomorphism above, gives an isomorphism of $G$-modules
\[
 R^i\ind_{G_1P}^G\bigl(M_s\otimes\Bbbk_{t\theta}^{(1)}\bigr)
 \simeq R^i\ind_P^G\Bbbk_{(s+pt)\theta}
\]
(see \cite[I.4.5(c)]{jantzen}).
Moreover, by Kempf's vanishing theorem (see \cite[II.4.6]{jantzen}), we have
\[
 R^i \ind_P^G \Bbbk_{(s+pt)\theta} \simeq
 \begin{cases}
  \ind_{B^-}^G \Bbbk_{(s+pt)\theta} & \text{if $i=0$;} \\
  0 & \text{if $i>0$.}
 \end{cases}
\]
Hence
\begin{align*}
 \mu(s+pt) & = [\ind_{B^-}^G \Bbbk_{(s+pt)\theta} : L(0)] \\
 & = \sum_{i\geq0} (-1)^i [R^i \ind_{G_1P}^G (M_s \otimes \Bbbk_{t\theta}^{(1)}) : L(0)] \\
 & = \sum_N [M_s : N] \sum_{i\geq0} (-1)^i [R^i \ind_{G_1P}^G (N \otimes \Bbbk_{t\theta}^{(1)}) : L(0)],
\end{align*}
where $N$ runs over simple $G_1P$-modules up to isomorphism and the last equality follows from the long exact sequence for derived functors.

We next determine which simple $G_1P$-modules $N$ can contribute to this sum.
Recall that $\xi \mapsto L(\xi)|_{G_1}$ is a bijection from weights $\xi = (\xi_1,\ldots,\xi_n) \in \Z^n$ satisfying $0 \leq \xi_i - \xi_{i+1} < p$ for all $1 \leq i <n$ and $0 \leq \xi_n < p$ to isomorphism classes of simple $G_1$-modules (see \cite[II.3.10 and II.3.15]{jantzen}).
Let $N$ be a simple $G_1P$-module and choose $\xi$ as above such that $\Hom_{G_1}(L(\xi),N) \ne 0$.
Then evaluation gives a $G_1P$-equivariant injection
\[
 L(\xi) \otimes \Hom_{G_1} (L(\xi),N) \rightarrow N
\]
(see \cite[I.6.15(2)]{jantzen}).
Since $N$ is simple, this is an isomorphism.
In particular, $\Hom_{G_1} (L(\xi), N)$ is simple as a $P^{(1)}$-module and hence isomorphic to $V^{(1)}$ for some simple $P$-module $V$.
Thus we obtain
\[
 N \simeq L(\xi)\otimes V^{(1)}, 
\]
so that
\begin{align*}
 R^i \ind_{G_1P}^G (N \otimes \Bbbk_{t\theta}^{(1)})
 & \simeq L(\xi) \otimes R^i \ind_{G_1P}^G ((V \otimes \Bbbk_{t\theta})^{(1)}) \\
 & \simeq L(\xi) \otimes (R^i \ind_P^G (V \otimes \Bbbk_{t\theta}))^{(1)}
\end{align*}
(see \cite[II.9.13]{jantzen}).
Since $G_1$ acts trivially on $(R^i \ind_P^G (V \otimes \Bbbk_{t\theta}))^{(1)}$, this implies that the restriction of $R^i \ind_{G_1P}^G (N \otimes \Bbbk_{t\theta}^{(1)})$ to $G_1$ is a direct sum of copies of $L(\xi)|_{G_1}$.
If $\xi \ne 0$, then the simple $G_1$-module $L(\xi)|_{G_1}$ is nontrivial and hence 
\[
 [R^i \ind_{G_1P}^G (N \otimes \Bbbk_{t\theta}^{(1)}) : L(0)] = 0
\]
for all $i \geq 0$.
Therefore, we may restrict the sum over $N$ to those with $\xi = 0$.

Let $N$ be a simple $G_1P$-module with $\xi = 0$, so that $N \simeq V^{(1)}$ for a simple $P$-module $V$.
Noting that the unipotent radical of $P$ acts trivially on $V$, we regard $V$ as a simple module for the standard Levi subgroup of $P$.
Let $\eta$ be its highest weight.
Suppose that $[M_s:N] \ne 0$, so that $p \eta$ is a weight of $M_s$.
By Lemma \ref{lem:finite-parabolic-character}, we may write
\[
 p \eta = \left( s - \sum_{i=2}^{n-1} a_i - c, a_2-b_2, \ldots, a_{n-1}-b_{n-1}, -s + \sum_{i=2}^{n-1} b_i + c \right)
\]
with $0 \leq a_i,b_i,c < p$.
Since $a_i-b_i$ is divisible by $p$, we have $a_i = b_i$ for all $i$ and hence $\eta = -j \theta$ for some $j \in \Z$.
Also, we have
\[
 s+pj = \sum_{i=2}^{n-1} a_i + c
\]
and $0 \leq s+pj \leq (n-1)(p-1)$, so that 
\[
 0 \leq j \leq n-2. 
\]
Thus, noting that $V \simeq \Bbbk_{-j\theta}$ and 
\[
 R^i \ind_{G_1P}^G (N \otimes \Bbbk_{t\theta}^{(1)}) \simeq (R^i \ind_P^G \Bbbk_{(t-j)\theta})^{(1)},
\]
we obtain
\begin{align*}
 \mu(s+pt) & = \sum_{j=0}^{n-2} [M_s : \Bbbk_{-j \theta}^{(1)}] \sum_{i \ge 0} (-1)^i [(R^i \ind_P^G \Bbbk_{(t-j)\theta})^{(1)} : L(0)] \\
 & = \sum_{j=0}^{n-2} [M_s : \Bbbk_{-j \theta}^{(1)}] \sum_{i \ge 0} (-1)^i [R^i \ind_P^G \Bbbk_{(t-j)\theta} : L(0)]
\end{align*}
for $t \ge 0$, where the second equality follows from the fact that Frobenius twist preserves the multiplicity of the trivial $G$-module.
Moreover, for $t \geq n-2$ and $0 \leq j \leq n-2$, we have
\[
 R^i \ind_P^G \Bbbk_{(t-j)\theta} \simeq
 \begin{cases}
  \ind_{B^-}^G \Bbbk_{(t-j)\theta} & \text{if $i=0$;} \\
  0 & \text{if $i>0$}
 \end{cases}
\]
(see \cite[II.4.6]{jantzen}).
This yields the desired recurrence formula for $\mu(s+pt)$.

It remains to show that $m_{s,0} = m_{s,n-2} = 1$.
Taking $t=0$ in the alternating-sum expression for $\mu(s+pt)$ above, we have
\[
 \mu(s) = \sum_{j=0}^{n-2} m_{s,j} \sum_{i \geq 0}(-1)^i [R^i \ind_P^G \Bbbk_{-j\theta} : L(0)].
\]
To compute the inner sum, we use the character identity
\[
 \chi(-j \theta) = \sum_{i \geq 0} (-1)^i \ch R^i \ind_P^G \Bbbk_{-j\theta}
\]
(see \cite[II.4.6(b)]{jantzen}).
Here
\[
 \chi(-j \theta) =
 \begin{cases}
  1 & \text{if $j=0$;} \\
  0 & \text{if $1 \leq j \leq n-2$}
 \end{cases}
\]
(see \cite[II.5.9]{jantzen}) since the transposition $(n-j,n)$ fixes $\rho - j\theta$ in the latter case.
Hence only the term with $j=0$ contributes and 
\[
 \mu(s) = m_{s,0}.
\]
This, together with Lemma \ref{lem:multiplicity-base-linkage}, gives $m_{s,0} = 1$.
To compute $m_{s,n-2}$, we use duality.
By Lemma \ref{lem:finite-parabolic-character}, we have
\[
 \ch M_0^* = e^{(p-1)(n-1)\theta} \ch M_0 = \ch (M_d \otimes \Bbbk_{(n-2)\theta}^{(1)}),
\]
noting that $\sum_{\alpha \in R^+ \setminus R_P^+} \alpha = (n-1) \theta$ and $(p-1)(n-1) = d+p(n-2)$.
Moreover, this character identity implies that $M_0^*$ and $M_d \otimes \Bbbk_{(n-2)\theta}^{(1)}$ have the same semisimplification.
To see this, it suffices to show that the formal characters of simple $G_1P$-modules are linearly independent.
As shown above, a simple $G_1 P$-module $N$ has the form $L(\xi) \otimes V^{(1)}$, where $\xi$ is a weight satisfying the prescribed conditions and $V$ is a simple $P$-module.
If $\eta$ is the highest weight of $V$ for the standard Levi subgroup of $P$, then $N$ has highest weight $\xi + p \eta$ with multiplicity one.
Also, the conditions on $\xi$ ensure that $\xi + p \eta$ uniquely determines $\xi$ and $\eta$, and hence the isomorphism class of $N$.
This proves the desired linear independence.
Thus 
\[
 [M_0^* : \Bbbk_{j\theta}^{(1)}] = [M_d \otimes \Bbbk_{(n-2)\theta}^{(1)}: \Bbbk_{j\theta}^{(1)}]
\]
for all $j$.
Since the left-hand side is $[M_0 : \Bbbk_{-j\theta}^{(1)}] = m_{0,j}$ and the right-hand side is $[M_d: \Bbbk_{(j-(n-2)) \theta}^{(1)}] = m_{d,n-2-j}$, we obtain
\[
 m_{0,n-2}=m_{d,0}=1, \quad
 m_{d,n-2}=m_{0,0}=1.
\]
This completes the proof.
\end{proof}

\subsection{Proof of Proposition \ref{prop:weyl-multiplicity}}

We show that $\mu(k_r) = 1$ by induction on $r$.
Since $k_0 = 0$ and $k_1 = p-n+1 = d$, the cases $r = 0$ and $1$ follow from Lemma \ref{lem:multiplicity-base-linkage}.

For $r \geq 2$, write $r = \sum_{i \geq 0} r_i 2^i$ and put
\[
 s = (p-n+1) r_0, \quad
 t = (p-1) \sum_{i\geq1}r_ip^{i-1}.
\]
Then $k_r = s+pt$, $s=0$ or $d$, and $t \geq p-1 \geq n-1$.
\begin{itemize}
\item
If $r_1 = 0$, then $t \equiv 0 \mod p$.
By Lemma \ref{lem:multiplicity-base-linkage}, we have $\mu(t-j) = 0$ for $0 < j \leq n-2$.
Hence, by Lemma \ref{lem:multiplicity-recurrence}, we have $\mu(s+pt) = m_{s,0} \mu(t) = \mu(t)$.
Since $t = k_{[r/2]}$, we obtain
\[
 \mu(k_r) = \mu(k_{[r/2]}).
\]
\item
If $r_1 = 1$, then $t \equiv p-1 \mod p$.
By Lemma \ref{lem:multiplicity-base-linkage}, we have $\mu(t-j) = 0$ for $0 \leq j < n-2$.
Hence, by Lemma \ref{lem:multiplicity-recurrence}, we have $\mu(s+pt) = m_{s,n-2} \mu(t-(n-2)) = \mu(t-(n-2))$.
Since $t-(n-2) = k_{[r/2]}$, we obtain
\[
 \mu(k_r) = \mu(k_{[r/2]}).
\]
\end{itemize}
In both cases, the induction hypothesis shows that $\mu(k_r) = 1$.
This completes the proof of Proposition \ref{prop:weyl-multiplicity}.

\end{document}